\documentclass[11pt,letterpaper]{amsart}
\usepackage{amsfonts}
\usepackage{amsmath}
\usepackage{amsthm}
\usepackage{amssymb}
\usepackage{amsmath,amscd}
\usepackage{subcaption}
\usepackage[pdffitwindow=false,
colorlinks=true,linkcolor=black,urlcolor=black,citecolor=black]{hyperref}
\usepackage{tabularx}
\usepackage{float}

\newtheorem{theorem}{Theorem}[section]
\newtheorem{lemma}[theorem]{Lemma}
\theoremstyle{definition}

\newtheorem{proposition}[theorem]{Proposition}
\newtheorem{corollary}[theorem]{Corollary}
\newtheorem{remark}[theorem]{Remark}
\numberwithin{equation}{section}
\newcommand{\spin}{\mathrm{Spin}}
\newcommand{\trace}{\mathrm{tr}}

\title{Examples of cohomogeneity one Einstein metrics via a structural criterion}
\author{Hanci Chi}
\address{Department of Applied Mathematics\\ Xi'an Jiaotong-Liverpool University\\ Suzhou 215123\\ China}
\email{hanci.chi@xjtlu.edu.cn}
\begin{document}
\maketitle
\begin{abstract}
We apply an existence theorem to construct positive cohomogeneity one Einstein metrics on compact double disk bundles arising from homogeneous sphere fibrations. When the fiber of the homogeneous fibration has dimension $2$ or $3$, we give explicit bounds on the structural constant that guarantee existence. We also give a sufficient condition for the resulting metrics to be inhomogeneous. Examples include certain $\mathbb S^3$-, $\mathbb S^4$-, and $\mathbb S^5$-bundles.
\end{abstract}

\let\thefootnote\relax\footnote{


The author is supported by the NSFC (No. 12301078).}


\section{Introduction}
The cohomogeneity one condition reduces the Einstein equation to a system of ordinary differential equations. In \cite[Theorem~1.1]{chi2024existence}, we established a sufficient condition for the existence of such metrics on double disk bundles of two summands type. The purpose of this article is to apply the existence theorem to construct Einstein metrics on compact double disk bundles and prove their inhomogeneity. We begin with a homogeneous
sphere fibration
\begin{equation}
\label{eqn_homogeneous fibration}
\mathbb{S}^{d_1}=\mathsf{H}/\mathsf{K}\hookrightarrow \mathsf{G}/\mathsf{K}\longrightarrow \mathsf{G}/\mathsf{H}=\mathcal{Q}^{d_2},
\end{equation}
where both the $\mathbb S^{d_1}$ fiber and the base $\mathcal Q^{d_2}$ are irreducible. The associated compact cohomogeneity one manifold $M$ is an $\mathbb S^{d_1+1}$-bundle over $\mathcal Q^{d_2}$, realized as a double disk bundle.

In the two summands type setting, the cohomogeneity one Einstein equation admits an ansatz of two diagonal metric components $f_1^2$ and $f_2^2$ for the vertical and horizontal distributions of the homogeneous fibration, respectively.
\begin{equation}
\label{eqn_diagonal coho1 metric}
dt^2+f_1^2\left.b\right|_{\mathfrak{h}/\mathfrak{k}}+f_2^2\left.b\right|_{\mathfrak{g}/\mathfrak{h}}.
\end{equation}
The cohomogeneity one Einstein equation is governed by the structural triple $(d_1,d_2,A)$, where $A\geq 0$ is the squared norm of the fundamental tensor of the Riemannian submersion \cite{o1966fundamental}. \begin{equation}
\label{eqn_Ricci tensor on G/K}
\begin{split}
r_1&=\frac{d_1-1}{f_1^2}+A\frac{f_1^2}{f_2^4},\quad r_2=\frac{d_2-1}{f_2^2}-2\frac{d_1}{d_2} A\frac{f_1^2}{f_2^4}.
\end{split}
\end{equation}

Determining the threshold $\chi_{d_1,d_2}$ in \cite{chi2024existence} explicitly can be computationally involved. For applications to concrete homogeneous fibrations, it is therefore useful to have simpler lower bounds that can be evaluated directly using $(d_1,d_2)$. In this paper, we derive such bounds for $d_1\in\{2,3\}$, and they provide easily verifiable sufficient conditions for the existence. When these simpler conditions do not apply, the original criterion remains available. 

Using these criteria, we obtain several families of cohomogeneity one Einstein metrics arising from homogeneous fibrations. We also establish sufficient conditions for the resulting Einstein metrics to be inhomogeneous. The examples of cohomogeneity one Einstein manifolds in this paper fall into the following five classes:
\begin{enumerate}
\item
$\mathbb{S}^3$-bundles over Wolf spaces;
\item
$\mathbb{S}^4$-bundles over non-symmetric strongly irreducible spaces;
\item
A $\mathbb{S}^5$-bundle over the quaternionic Grassmannian $\mathrm{Gr}_2(\mathbb{H}^{m+2})$;
\item
$\mathbb{S}^4$-bundles over products of strongly irreducible spaces;
\item
$\mathbb{S}^4$-bundles over a product of Ledger--Obata spaces.
\end{enumerate}

The paper is organized as follows. In Section \ref{sec_Brief summary of the existence theorem}, we recall the existence criterion established in our previous works and derive the lower bounds for the existence threshold. In Section \ref{sec_Inhomogeneity of the Einstein metrics}, we establish a sufficient condition ensuring that the Einstein metrics obtained from our existence criterion are inhomogeneous. Finally, Section \ref{sec_Examples} is devoted to the construction and analysis of the examples listed above.

\section{Brief summary of the existence theorem}
\label{sec_Brief summary of the existence theorem}
In this section, we recall the existence theorem established in \cite{chi2024existence,chi2025non}. We include the relevant dynamical system and state the main results for the reader's convenience. We refer the reader to the original paper for further details. 

We consider the cohomogeneity one Einstein equation associated to ansatz \eqref{eqn_diagonal coho1 metric}. By introducing a normalized orbit space parameter $\eta$ defined by $d\eta=\sqrt{\trace^2(L)+n\Lambda} dt$, where $L$ is the shape operator of $\mathsf{G}/\mathsf{K}$ in $M$, and by introducing the corresponding normalized variables $(X_1,X_2,Y,Z)$, the Einstein equation can be transformed into the following polynomial dynamical system:
\begin{equation}
\label{eqn_New Einstein equation}
\begin{split}
X_i'&=X_iH\left(G+\frac{1-H^2}{n}-1\right)+R_i-\frac{1-H^2}{n},\quad i=1,2;\\
Y'&=Y\left(H\left(G+\frac{1-H^2}{n}\right)-X_1\right),\\
Z'&=Z\left(H\left(G+\frac{1-H^2}{n}\right)+X_1-2X_2\right),\\
\end{split}
\end{equation}
with the constraint 
\begin{equation}
\label{eqn_conservation equation for 1}
\mathcal{E}: \left\{\frac{1}{n-1}\left(G-H^2+d_1R_1+d_2R_2\right)=\frac{1-H^2}{n}\right\}\cap \{Y,Z\geq 0\}\cap \{H^2\leq 1\}, 
\end{equation}
where 
\begin{equation}
\label{eqn_curvature for G/K}
\begin{split}
&n:=d_1+d_2\\
&G:=d_1X_1^2+d_2X_2^2,\quad H:=d_1X_1+d_2X_2,\\
&R_1:=(d_1-1)Y^2+AZ^2,\quad R_2:=(d_2-1)YZ-\frac{2d_1}{d_2}AZ^2.
\end{split}
\end{equation}

Under this normalization, the smooth collapsing conditions at the two singular orbits correspond to critical points $p_0^+$ and $p_0^-$ of the dynamical system. A local analysis shows that:
\begin{lemma}
\label{lem_local}
There exists a continuous 1-parameter family of integral curve $\gamma_s$ that emanates $p_0^+$. Correspondingly, there exists a continuous 1-parameter family of locally defined positive Einstein metrics on the tubular neighborhood around $\mathsf{G}/\mathsf{H}$.
\end{lemma}
Thus, constructing a smooth cohomogeneity one Einstein metric amounts to finding an integral curve in $\mathcal{E}$ that joins these two critical points. 

The principal orbits considered admit two homogeneous invariant Einstein metrics, characterized by $\frac{f_1^2}{f_2^2}=\frac{Z}{Y}=\mu_1,\mu_2,$ where $\mu_i$'s are the positive solutions of the algebraic equation $R_1=R_2$.
The existence theorem is obtained by a global barrier argument. More precisely, for a sufficiently small $A>0$, one can find an integral curve $\gamma_{s_\bullet}$ emanating from $p_0^+$ that intersects the hypersurface $\{H=0\}$ at a point satisfying $X_2>X_1$. A continuity argument then yields a critical parameter $s_\star$ for which the corresponding integral curve intersects $$
\Gamma:=\mathcal{E}\cap \{X_1=X_2=0\}.
$$ By the $\mathbb{Z}_2$-symmetry of the system, this curve extends to a heteroclinic orbit connecting $p_0^+$ and $p_0^-$, and hence gives rise to a smooth cohomogeneity one Einstein metric. On the other hand, if the constant $A$ is too large, the inequality $X_1>X_2$ holds along all $\gamma_{s}$, and none of the integral curve joins $p_0^\pm$. We summarize the resulting existence criterion in the following theorem.
\begin{theorem}
\label{thm_main 1}
For any $(d_1,d_2)$ with $d_1,d_2\geq 2$, there exists a constant $\chi_{d_1,d_2}\in \left(0,\frac{d_2(d_2-1)^2}{d_1^2(d_1d_2-d_2+4)}\right]$ such that if $\mathsf{G}/\mathsf{K}$ is a principal orbit with the structural triple $(d_1,d_2,A)$ and $A\in (0,\chi_{d_1,d_2})$, there exists at least one cohomogeneity one Einstein metric on $M$, represented by the integral curve $\gamma_{s_\star}$, with $s_\star \geq \frac{d_1}{d_2-1}$. The integral curve remains in the set 
$$
\mathcal{E}^+_0:=\mathcal{E}\cap \{X_2,X_1-X_2>0\}\cap \{Z, \mu_1 Y- Z>0\}
$$
before intersecting $\Gamma$.
%
\end{theorem}

The existence threshold $\chi_{d_1,d_2}$ is defined by minimizing algebraic functions and has a substantially more complicated expression. 
In particular, directly verifying the condition $A<\chi_{d_1,d_2}$ can be cumbersome for concrete examples. To facilitate its application, we establish explicit lower bounds for $\chi_{d_1,d_2}$ with $d_1\in\{2,3\}$, which are more readily computable. The proofs of these algebraic estimates are deferred to Proposition \ref{prop_tilde_chi} in the Appendix. As an immediate consequence, we obtain the following convenient sufficient condition for the existence of cohomogeneity one Einstein metrics.
\begin{corollary}
\label{cor_d1=2,3}
For $d_1\in\{2,3\}$, define 
$$\tilde{\chi}_{d_1,d_2}=
\left\{
\begin{array}{ll}
4d_2\frac{(d_2-1)^2}{(d_2+8)^2}&d_1=2\\
d_2\frac{(d_2-1)^2}{(d_2+8)^2}&d_1=3
\end{array}\right.
$$
Let $\mathsf{G}/\mathsf{K}$ be a principal orbit with structural triple $(d_1,d_2,A)$. If $d_1\in \{2,3\}$ and  $A\in (0, \tilde{\chi}_{d_1,d_2}]$, there exists at least one cohomogeneity one Einstein metric on $M$.
\end{corollary}

\section{Inhomogeneity of the Einstein metrics}
\label{sec_Inhomogeneity of the Einstein metrics}
We discuss the inhomogeneity of the Einstein metric represented by $\gamma_{s_\star}$. The integral curve intersects $\Gamma$ with 
$$\frac{f_1^2}{f_2^2}=\frac{Z}{Y}=\mu_\star\in (\mu_2,\mu_1).$$ The ratio defines the totally geodesic principal orbit $(\mathsf{G}/\mathsf{K}, g_{\mathsf{G}/\mathsf{K}}(\mu))$, whose intrinsic geometry of $(\mathsf{G}/\mathsf{K},g_{\mathsf{G}/\mathsf{K}}(\mu_\star))$ helps prove the inhomogeneity of the cohomogeneity one Einstein metric \cite[Page 171]{bohm_inhomogeneous_1998}. We summarize the argument into the following lemma.
\begin{lemma}
\label{lem_inhomogeneity}
Let $\mu_\star$ be the value of $\frac{f_1^2}{f_2^2}$ at the totally geodesic principal orbit of the Einstein metric represented by $\gamma_{s_\star}$. If $g_{\mathsf G/\mathsf K}(\mu_\star)$ has nonnegative sectional curvature, then this Einstein metric is inhomogeneous.
\end{lemma}

\begin{proof}

By \cite[Proposition 4.10]{chi2025non}, the integral curve $\gamma_{s_\star}$ intersects $\Gamma\cap \{R_1-R_2<0\}$ along $kX_1=X_2$ for some $k\in [0,1]$. Therefore, the inequality $R_i-\frac{1}{n}\leq 0$ holds for $i=1,2$. The normalized normal-tangential sectional curvatures are
$$
\frac{1}{\trace^2(L)+n\Lambda}\frac{\ddot{f}_i}{f_i}=X_i^2-HX_i+R_i-\frac{1-H^2}{n};
$$
see \cite[(2.3)]{chi2024existence}.
It is clear that $-\frac{\ddot{f}_i}{f_i}\geq 0$ on the totally geodesic principal orbit, where $X_i=0$. Since the tangential sectional curvatures of the totally geodesic principal orbit agree with those of the intrinsic homogeneous metric. Together with the non-negativity of the normal-tangential sectional curvatures, this shows that the ambient metric has non-negative sectional curvature along the totally geodesic principal orbit. If the ambient Einstein metric were homogeneous, its sectional curvature would therefore be non-negative everywhere. In particular, the inequality $\ddot{f_2}\leq 0$ holds along the entire cohomogeneity one manifold. Since $\dot{f}_2$ vanishes at both singular orbits, $f_2$ must be constant, which contradicts the construction.
\end{proof}

In some important examples, the homogeneous metric $g_{\mathsf G/\mathsf K}(\mu_1)$ has non-negative sectional curvature. This is the case, for instance, for the Hopf fibrations and for the twistor bundles over quaternionic projective spaces considered below, where the metric $g_{\mathsf{G}/\mathsf{K}}(\mu_1)$ is the standard metric on $\mathbb{S}^{4m+3}$ or on $\mathbb{CP}^3$. Since $\mu_\star<\mu_1$, the metric $g_{\mathsf G/\mathsf K}(\mu_\star)$ has non-negative sectional curvatures \cite{cheeger1973some}. Lemma \ref{lem_inhomogeneity} gives the inhomogeneity of the resulting cohomogeneity one Einstein metrics.

\begin{remark}
In general, the non-negative curvature of the homogeneous metric $g_{\mathsf{G}/\mathsf{K}}(\mu)$ is not determined solely by the structural triple $(d_1,d_2,A)$. For example, the twistor fibrations
$$
\mathbb{S}^2\hookrightarrow \mathbb{CP}^3
\longrightarrow \mathbb{HP}^1,\quad
\mathbb{S}^2\hookrightarrow SU(3)/T^2
\longrightarrow\mathbb{CP}^2
$$
have the same structural triple $(d_1,d_2,A)=(2,4,1)$. However, the metric $g_{\mathbb{CP}^3}(\mu_1)$
has positive sectional curvature, whereas $g_{SU(3)/T^2}(\mu_1)$ is not non-negatively curved.
\end{remark}

In cases where $g_{\mathsf G/\mathsf K}(\mu_1)$ is not non-negatively curved, we seek a different homogeneous metric on the principal orbit that has non-negative sectional curvature. A natural choice is a normal homogeneous metric $g_{\mathsf G/\mathsf K}(\mu_\bullet)$ induced by a bi-invariant inner product $Q$ on $\mathfrak g$, which always has non-negative sectional curvature. As the fiber $\mathsf{H}/\mathsf{K}$ is symmetric, The sectional curvature of $g_{\mathsf G/\mathsf K}(\mu)$ is non-negative for $0<\mu\leq\frac{4}{3}\mu_\bullet$ by \cite[Theorem 0.1]{schwachhofer2009homogeneous}. It therefore suffices to show that
\begin{equation}
\label{eqn_bullet and star}
\frac{4}{3}\mu_\bullet \geq \mu_\star.
\end{equation}
In particular, if $\mathsf{G}$ is simple, we let $g_{\mathsf{G}/\mathsf{K}}(\mu_\bullet)$ be the standard homogeneous metric induced by $-B_\mathfrak{g}$. 

In many examples considered below, we often have $\mu_\bullet \in [\mu_2,\mu_1)$. While $\mu_\bullet$ can be directly computed, the ratio $\mu_\star$ is less explicit. We thus derive an upper bound for $\mu_\star$ that can be compared directly with $\mu_\bullet$. 

\begin{proposition}
\label{prop_estimate for mustar}
Suppose $\mathsf{G}/\mathsf{K}$ is a principal orbit with $d_1\geq 3$ and $A<\chi_{d_1,d_2}$, or $\mathsf{G}/\mathsf{K}$ is a principal orbit with $d_1=2$, $d_2\geq 8$ and $A\leq \tilde{\chi}_{2,d_2}$. Then $\mu_\star<\frac{2d_1}{d_2-1}$.
\end{proposition}
\begin{proof}
Define $$\tilde{A}_{d_1,d_2}=\frac{d_2(d_1+1)(d_2-1)^2}{4d_1^2(n+d_1)}.$$
We have $\chi_{d_1,d_2}\leq \frac{d_2(d_2-1)^2}{d_1^2(d_1d_2-d_2+4)}\leq \tilde{A}_{d_1,d_2}$ for $d_1\geq 3$ and $\tilde{\chi}_{2,d_2}\leq \tilde{A}_{2,d_2}$ for $d_2\geq 8$. In either case, the assumptions of the proposition imply
$$
A\leq \tilde A_{d_1,d_2}.
$$
We now introduce the auxiliary function
$$U=Y-\frac{d_2-1}{2d_1}Z+X_2-X_1.$$ 
We have
\begin{equation}
\label{eqn_derivative of U}
\begin{split}
U'&=U\left(H\left(G+\frac{1-H^2}{n}\right)-(d_1-1)Y+\frac{(d_1+1)(d_2-1)}{2d_1}Z-d_1X_1+(d_1-1)X_2\right)\\
&\quad +\left(\frac{(d_1+1)(d_2-1)^2}{4d_1^2}-\frac{n+d_1}{d_2}A\right)Z^2+(n-1)(X_1-X_2)X_2.
\end{split}
\end{equation}

Since $A\leq \tilde{A}_{d_1,d_2}$, the last two terms in \eqref{eqn_derivative of U} are non-negative if the integral curve is in $\mathcal{E}_0^+$.

By the linearized solution in \cite{chi2024existence}, we have 
$$
U(\gamma_s)\sim (n-1)((d_2-1)s-d_1)e^{\frac{2}{d_1}\eta}+O\left(e^{\left(\frac{2}{d_1}+\epsilon\right)\eta}\right)
$$
near $p_0^+$.
Since $s_\star\geq \frac{d_1}{d_2-1}$, and the coefficient of $U$ in \eqref{eqn_derivative of U} is initially negative at $p_0^+$, the function $U$ is initially positive along $\gamma_{s_\star}$. It follows that 
$$
\left(\frac{Z}{Y}\right)'=2\frac{Z}{Y}\left(Y-\frac{d_2-1}{2d_1}Z-U\right)<2\frac{Z}{Y}\left(Y-\frac{d_2-1}{2d_1}Z\right)
$$
while $\gamma_{s_\star}$ is in $\mathcal{E}_0^+$.  Therefore, the inequality $\frac{Z}{Y}<\frac{2d_1}{d_2-1}$ holds while $\gamma_{s_\star}$ is in $\mathcal{E}_0^+$. We conclude that $\mu_\star< \frac{2d_1}{d_2-1}$.
\end{proof}
By \eqref{eqn_bullet and star} and Proposition \ref{prop_estimate for mustar}, we have the following criterion for inhomogeneity.
\begin{lemma}
\label{lem_inhomogeneity-2}
The cohomogeneity one Einstein metrics from Theorem \ref{thm_main 1} and Corollary \ref{cor_d1=2,3} are inhomogeneous if $d_1\geq 3$ and $\frac{3d_1}{2(d_2-1)}\leq \mu_\bullet$. The cohomogeneity one Einstein metrics from Corollary \ref{cor_d1=2,3} are inhomogeneous if $d_1=2$, $d_2\geq 8$ and $\frac{3d_1}{2(d_2-1)}\leq \mu_\bullet$.
\end{lemma}

\section{Examples}
The purpose of this section is to illustrate how the existence theorem applies to a range of homogeneous fibrations. We begin with the classical twistor and Konishi fibrations over Wolf spaces. We then consider Konishi-type constructions associated to non-symmetric strongly isotropy irreducible spaces. The next three subsections show that the method also applies when the principal orbit has more than two isotropy summands, provided that the cohomogeneity one Einstein equation admits a subsystem for ansatz \eqref{eqn_diagonal coho1 metric}.

To compute the structural constant $A$ in each example, we use the following normalization. For a homogeneous background metric $\tilde b$, the Ricci endomorphism of
$\tilde f_1^2\left.\tilde{b}\right|_{\mathfrak{h}/\mathfrak{k}}+\tilde f_2^2\left.\tilde{b}\right|_{\mathfrak{g}/\mathfrak{h}}$ is
$$
\tilde r_1=\frac{C_v}{\tilde f_1^2}
    +C_A\frac{\tilde f_1^2}{\tilde f_2^4},
\qquad
\tilde r_2=\frac{C_h}{\tilde f_2^2}
    -\frac{2d_1}{d_2}C_A\frac{\tilde f_1^2}{\tilde f_2^4}
$$
for some constants $(C_v,C_h,C_A)$.
Set $\left.b\right|_{\mathfrak{h}/\mathfrak{k}}=\frac{C_v}{d_1-1}\left.\tilde{b}\right|_{\mathfrak{h}/\mathfrak{k}}$ and $\left.b\right|_{\mathfrak{g}/\mathfrak{h}}=\frac{C_h}{d_2-1}\left.\tilde{b}\right|_{\mathfrak{g}/\mathfrak{h}}$ for the horizontal distribution. Writing the same metric as
$f_1^2\left.b\right|_{\mathfrak{h}/\mathfrak{k}}+f_2^2\left.b\right|_{\mathfrak{g}/\mathfrak{h}}$ gives the normalized Ricci
endomorphism~\eqref{eqn_Ricci tensor on G/K} with
$$
A=C_A\frac{C_v(d_2-1)^2}{C_h^2(d_1-1)}.
$$
When $\tilde b$ is the chosen normal homogeneous reference metric,
its parameter in this normalization is $\mu_\bullet=\frac{C_h(d_1-1)}{C_v(d_2-1)}$.

\label{sec_Examples}
\subsection{Sphere bundles over Wolf spaces}
\label{subsec_wolf}
Let $\mathcal{W}:=\mathsf{G}/\mathsf{H}$ be a Wolf space, that is, a compact, simply connected, irreducible quaternionic-K\"ahler symmetric space. Each Wolf space admits a natural twistor fibration
$$
\mathbb{S}^2\longrightarrow
\mathcal{Z}:=\mathsf{G}/\mathsf{K}\longrightarrow \mathcal{W}.
$$
where $\mathcal{Z}$ is a homogeneous complex manifold. The corresponding group triples are listed in Table~\ref{table: S2_bundle_over_a_wolf_space}. These fibrations are of two summands type. In the first case, the isotropy representation of the principal orbit has three irreducible summands; the two horizontal summands are assigned the same scale in the metric ansatz~\eqref{eqn_diagonal coho1 metric}. In the remaining cases, the fiber and the singular orbit are isotropy irreducible.

\begin{table}[ht]
\centering
\begin{tabular}{|l|l|l|c|}
\hline
$\mathsf K$ & $\mathsf H$ & $\mathsf G$ & $q:=\dim_{\mathbb H}\mathcal W$ \\[1ex]
\hline
$S(U(m)\times U(1)\times U(1))$
& $S(U(m)\times U(2))$ & $SU(m+2)$ & $m$ \\[1ex]

$SO(m)\times U(2)$
& $SO(m)\cdot SO(4)$ & $SO(m+4)$ & $m$ \\[1ex]

$Sp(m)\times U(1)$
& $Sp(m)\cdot Sp(1)$ & $Sp(m+1)$ & $m$ \\[1ex]

$U(2)$ & $SO(4)$ & $G_2$ & $2$ \\[1ex]

$Sp(3)\cdot U(1)$ & $Sp(3)\cdot Sp(1)$ & $F_4$ & $7$ \\[1ex]

$SU(6)\cdot U(1)$ & $SU(6)\cdot Sp(1)$ & $E_6$ & $10$ \\[1ex]

$\spin(12)\cdot U(1)$ & $\spin(12)\cdot Sp(1)$ & $E_7$ & $16$ \\[1ex]

$E_7U(1)$ & $E_7\cdot Sp(1)$ & $E_8$ & $28$ \\[1ex]
\hline
\end{tabular}
\caption{Group triples for the twistor fibrations over Wolf spaces.}
\label{table: S2_bundle_over_a_wolf_space}
\end{table}

We compute the structural constant using the standard homogeneous metric $\tilde{b}$ induced by the negative Killing form $-B_{\mathfrak g}$. By \cite{wang1986existence,arvanitoyeorgos2011invariant}, the Ricci endomorphism of the corresponding homogeneous metric is given by
\begin{equation}
\label{eqn_Ricci tensor in WZ86}
\begin{split}
\tilde{r}_1&=\frac{\alpha}{2}\frac{1}{\tilde{f}_1^2}+\frac{1-\alpha}{4}\frac{\tilde{f}_1^2}{\tilde{f}_2^4},\\
\quad \tilde{r}_2&=\frac{1}{2}\frac{1}{\tilde{f}_2^2}-\frac{d_1(1-\alpha)}{2d_2}\frac{\tilde{f}_1^2}{\tilde{f}_2^4},\quad \alpha=\frac{2}{q+2}.
\end{split}
\end{equation}

Rescale $\tilde{b}$ on the two summands so that the Ricci endomorphism takes the form~\eqref{eqn_Ricci tensor on G/K}. We obtain
$$(d_1,d_2,A,\mu_\bullet)=\left(2,4q,\tilde{\chi}_{2,4q},\frac{q+2}{2(4q-1)}\right).$$ 
The existence of an Einstein metric on the associated $\mathbb{S}^3$-bundle over $\mathcal{W}$ follows from Corollary \ref{cor_d1=2,3}. Moreover,
$$\mu_\bullet\geq \frac{3d_1}{2(d_2-1)}$$ for $q\geq 4$. Hence the resulting Einstein metrics are inhomogeneous for $q\geq 4$ by Lemma \ref{lem_inhomogeneity-2}.

For the third row of Table \ref{table: S2_bundle_over_a_wolf_space}, the twistor fibration is 
$$\mathbb{S}^2\longrightarrow \mathbb{CP}^{2m+1}\longrightarrow \mathbb{HP}^{m}.$$ 
The associated cohomogeneity one space is denoted by $F^{m+1}$ in \cite{bohm_inhomogeneous_1998}. In this case, the Fubini--Study metric on $\mathbb{CP}^{2m+1}$ is $g_{\mathsf{G}/\mathsf{K}}(\mu_1)$. Therefore, the Einstein metric on $F^{m+1}$ is inhomogeneous for every $m\geq 1$ by Lemma \ref{lem_inhomogeneity}. These metrics recover the examples found numerically in \cite{gibbons_einstein_1990,bohm_inhomogeneous_1998,dancer_cohomogeneity_2013}.

We next consider the Konishi bundle over $\mathcal{W}$. The isotropy group $\mathsf{H}$ has the form $\mathsf{L}\cdot Sp(1)$ for a suitable Lie group $\mathsf{L}$. The Konishi bundle \cite{konishi1975manifolds} is the homogeneous fibration
\begin{equation}
\label{eqn_konishi}
SO(3)\longrightarrow
\mathcal S:=\frac{\mathsf G\times Sp(1)}{\mathsf L\cdot\operatorname{diag}(Sp(1))}
\longrightarrow
\mathcal W:=\frac{\mathsf G\times Sp(1)}{\mathsf L\cdot Sp(1)\times Sp(1)}.
\end{equation}
All Konishi bundles have the same structural triple,
$$
(d_1,d_2,A)=\left(3,4q,\tilde\chi_{3,4q}\right).
$$
Thus the existence result of \cite{bohm_inhomogeneous_1998,chi2024positive} applies to the associated cohomogeneity one orbifold. In general, lifting the $SO(3)$-bundle to an $\mathbb{S}^3$-bundle is obstructed by the Marchiafava--Romani class; see \cite{marchiafava1975sui}. By \cite{salamon1982quaternionic}, among the Wolf spaces this lift is possible only over $\mathbb{HP}^m$, where the lifted Konishi bundle coincides with the quaternionic Hopf fibration
$$
\mathbb S^3\hookrightarrow \mathbb S^{4m+3}
\longrightarrow \mathbb{HP}^m.
$$
Since $g_{\mathsf G/\mathsf K}(\mu_1)$ is the standard metric on the sphere, Lemma~\ref{lem_inhomogeneity} implies that the resulting Einstein metric on $\mathbb{HP}^{m+1}\sharp\overline{\mathbb{HP}}^{m+1}$ is inhomogeneous. We summarize the above conclusions in the following theorem.

\begin{theorem}
\label{thm_sphere_Wolf}
Let $\mathcal W$ be a Wolf space, and let $\mathcal Z$ and $\mathcal S$ denote its twistor and Konishi bundles, respectively.

There exists at least one Einstein metric on the $\mathbb{S}^3$-bundle over $\mathcal{W}$ with $\mathcal{Z}$ as its principal orbit. These Einstein metrics are inhomogeneous if $\mathcal{Z}=\mathbb{CP}^{2m+1}$, or $\dim_\mathbb{H}(\mathcal{W})\geq 4$.

There exists at least one Einstein metric on the $\Sigma \mathbb{RP}^3$-bundle over $\mathcal{W}$ with $\mathcal{S}$ as its principal orbit, where $\Sigma \mathbb{RP}^3$ is the suspension of $\mathbb{RP}^3$. If $\mathcal{W}=\mathbb{HP}^m$, the bundle can be lifted to an $\mathbb{S}^4$-bundle, and the Einstein metric is inhomogeneous.
\end{theorem}

\subsection{$\mathbb{S}^3$-bundles over non-symmetric strongly isotropy irreducible spaces}
We now seek further examples beyond the twistor and Konishi fibrations over Wolf spaces. The classification results in \cite{dickinson_geometry_2008,he2012cohomogeneity} provide a natural starting point: among the homogeneous spaces with compact simple $\mathsf{G}$ and exactly two irreducible isotropy summands. We therefore consider constructions in which the principal orbit $\mathsf{G}/\mathsf{K}$ has a semisimple $\mathsf{G}$.

The classification of isotropy irreducible spaces is naturally formulated in terms of Lie algebra inclusions, and a subalgebra isomorphic to $\mathfrak{sp}(1)$ does not necessarily integrate to a subgroup $Sp(1)$. For example, the maximal subalgebra \(\mathfrak{sp}(1)_{\max}\subset\mathfrak g_2\) integrates to \(\mathrm{SO}(3)_{\max}\subset G_2\), rather than to \(\mathrm{Sp}(1)\). We therefore work at the Lie algebra level in the following discussion first and then specifying the global group forms.

Let $\mathfrak{l}$ be a Lie algebra containing a subalgebra $\mathfrak{m}\oplus\mathfrak{sp}(1)$ such that the isotropy representation of $\mathfrak m\oplus\mathfrak{sp}(1)$ on
$
\mathfrak l/(\mathfrak m\oplus\mathfrak{sp}(1))
$
is irreducible. We consider the Lie algebra triple
$$
\mathfrak k=\mathfrak m\oplus\operatorname{diag}(\mathfrak{sp}(1)),\quad
\mathfrak h=\mathfrak m\oplus\mathfrak{sp}(1)\oplus\mathfrak{sp}(1),\quad
\mathfrak g=\mathfrak l\oplus\mathfrak{sp}(1).
$$
This gives rise, at the group level, to a homogeneous fibration triple $(\mathsf{K},\mathsf{H},\mathsf{G})$, whose fiber is either $\mathbb S^3$ or $\mathrm{SO}(3)$, depending on the global group forms.

When the corresponding homogeneous space is symmetric, this construction is the Lie-algebraic setting underlying the Konishi bundle; see \cite[Table 1, 7.102]{besse2007einstein}. We focus on the non-symmetric cases, using the classification in \cite[Tables 5 and 6, 7.106--7.107]{besse2007einstein}. For each case, the associated global homogeneous fibration will be considered separately.

With $\mathfrak{sp}(1)\subset \mathfrak{l}$, we use the standard homogeneous background metric $\tilde{b}$ induced by the negative Killing forms $-B_\mathfrak{l}-B_\mathfrak{l}$, and write
$$
B_{\mathfrak{sp}(1)}=\alpha\,B_{\mathfrak l}|_{\mathfrak{sp}(1)},
\qquad
B_{\mathfrak m}=\beta\,B_{\mathfrak l}|_{\mathfrak m}
$$
for some $\alpha,\beta>0$. The Lie-theoretic data are listed in Table \ref{tab_nonsymmetric Type III}.

\begin{table}[H]
\centering
\begin{tabular}{|l|l|c|c|c|c|}
\hline
$\mathfrak{m}$ & $\mathfrak{l}$ & $d_2=\dim(\mathfrak{l})-\dim(\mathfrak{m})-3$ & $\alpha$ & $\beta$ & $\dim(\mathfrak{m})$ \\[1ex]
\hline
$\{0\}$ & $\mathfrak{sp}(2)$ & $7$ & $\frac1{15}$ & -- & $0$ \\[1ex]

$\{0\}$ & $\mathfrak{g}_2$ & $11$ & $\frac1{56}$ & -- & $0$ \\[1ex]

$\mathfrak{su}(m)$ & $\mathfrak{su}(2m)$ & $3(m^2-1),\ m\geq3$ & $\frac1{m^2}$ & $\frac14$ & $m^2-1$ \\[1ex]

$\mathfrak{so}(m)$ & $\mathfrak{sp}(m)$ & $\frac{3}{2}(m+2)(m-1),\ m\geq3$ & $\frac{2}{m(m+1)}$ & $\frac{m-2}{4(m+1)}$ & $\frac{m(m-1)}2$ \\[1ex]

$\mathfrak{sp}(m)$ & $\mathfrak{so}(4m)$ & $3(2m+1)(m-1),\ m\geq2$ & $\frac1{m(2m-1)}$ & $\frac{m+1}{4m-2}$ & $m(2m+1)$ \\[1ex]

$\mathfrak{g}_2$ & $\mathfrak{f}_4$ & $35$ & $\frac1{36}$ & $\frac49$ & $14$ \\[1ex]

$\mathfrak{f}_4$ & $\mathfrak{e}_7$ & $78$ & $\frac1{27}$ & $\frac12$ & $52$ \\[1ex]
\hline
\end{tabular}
\caption{Lie-theoretic data for the non-symmetric strongly isotropy irreducible constructions.}
\label{tab_nonsymmetric Type III}
\end{table}

For these principal orbits, the homogeneous metric $g_{\mathsf G/\mathsf K}(\mu)$ is normal homogeneous whenever $\mu\leq\mu_\bullet$; see \cite{d1979naturally}. The structural constant and the normal homogeneous parameter are
\begin{equation}
\label{eqn_nonsymmetric_A_mu}
\begin{split}
A&=\frac{\alpha(1-\alpha)}
{\bigl(d_2+2\dim(\mathfrak{m})(1-\beta)+6(1-\alpha)\bigr)^2}
\frac{d_2^2(d_2-1)^2}{2},\\
\mu_\bullet&=\frac{4}{\alpha(d_2-1)}
\left(\frac12+\frac{\dim(\mathfrak{m})(1-\beta)}{d_2}
+\frac{3(1-\alpha)}{d_2}\right).
\end{split}
\end{equation}
Data in Table \ref{tab_nonsymmetric_A_comparison} show that Corollary~\ref{cor_d1=2,3} applies directly all cases in Table~\ref{tab_nonsymmetric Type III} and yields an Einstein metric on the associated cohomogeneity one space. Moreover, Table~\ref{tab_nonsymmetric_mu_comparison} shows that
$\mu_\bullet\geq\frac{2d_1}{d_2-1}$
for all the listed examples. Lemma~\ref{lem_inhomogeneity-2} therefore implies that all these Einstein metrics are inhomogeneous.
\begin{table}[H]
\centering
\setlength{\tabcolsep}{4pt}
\begin{tabular}{|l|l|c|c|}
\hline
$\mathfrak m$ & $\mathfrak l$ & $A$ & $\widetilde\chi_{3,d_2}$ \\[1ex]
\hline
$\{0\}$ & $\mathfrak{sp}(2)$ & $\frac{28}{81}\approx0.35$ & $\frac{28}{25}=1.12$ \\[1ex]

$\{0\}$ & $\mathfrak{g}_2$ & $\frac{1375}{3698}\approx0.37$ & $\frac{1100}{361}\approx3.05$ \\[1ex]

$\mathfrak{su}(m)$ & $\mathfrak{su}(2m)$
& $\frac{2(3m^2-4)^2(m^2-1)}{(3m^2+4)^2}$
& $\frac{3(3m^2-4)^2(m^2-1)}{(3m^2+5)^2}$ \\[1ex]

$\mathfrak{so}(m)$ & $\mathfrak{sp}(m)$
& $\frac{(m+2)(m-1)(3m^2+3m-8)^2}{(3m^2+2m+8)^2}$
& $\frac{3(m+2)(m-1)(3m^2+3m-8)^2}{2(3m^2+3m+10)^2}$ \\[1ex]

$\mathfrak{sp}(m)$ & $\mathfrak{so}(4m)$
& $\frac{(2m+1)(m-1)(6m^2-3m-4)^2}{2(3m^2-m+2)^2}$
& $\frac{3(2m+1)(m-1)(6m^2-3m-4)^2}{(6m^2-3m+5)^2}$ \\[1ex]

$\mathfrak{g}_2$ & $\mathfrak{f}_4$ & $\frac{10115}{1682}\approx6.01$ & $\frac{40460}{1849}\approx21.88$ \\[1ex]

$\mathfrak{f}_4$ & $\mathfrak{e}_7$ & $\frac{77077}{2209}\approx34.89$ & $\frac{231231}{3698}\approx62.53$ \\[1ex]
\hline
\end{tabular}
\caption{Structural constant $A$ and the $\widetilde\chi_{3,d_2}$ threshold for the examples in Table~\ref{tab_nonsymmetric Type III}.}
\label{tab_nonsymmetric_A_comparison}
\end{table}

\begin{table}[H]
\centering
\setlength{\tabcolsep}{5pt}
\begin{tabular}{|l|l|c|c|}
\hline
$\mathfrak m$ & $\mathfrak l$ & $\mu_\bullet$ & $\frac{2d_1}{d_2-1}$ \\[1ex]
\hline
$\{0\}$ & $\mathfrak{sp}(2)$ & $9$ & $1$ \\[1ex]

$\{0\}$ & $\mathfrak{g}_2$ & $\frac{86}{5}$ & $\frac35$ \\[1ex]

$\mathfrak{su}(m)$ & $\mathfrak{su}(2m)$ & $\frac{3m^2+4}{3m^2-4}$ & $\frac{6}{3m^2-4}$ \\[1ex]

$\mathfrak{so}(m)$ & $\mathfrak{sp}(m)$
& $\frac{3m^2+2m+8}{3m^2+3m-8}$
& $\frac{12}{3m^2+3m-8}$ \\[1ex]

$\mathfrak{sp}(m)$ & $\mathfrak{so}(4m)$
& $\frac{2(3m^2-m+2)}{6m^2-3m-4}$
& $\frac{6}{6m^2-3m-4}$ \\[1ex]

$\mathfrak{g}_2$ & $\mathfrak{f}_4$ & $\frac{58}{17}$ & $\frac3{17}$ \\[1ex]

$\mathfrak{f}_4$ & $\mathfrak{e}_7$ & $\frac{94}{77}$ & $\frac6{77}$ \\[1ex]
\hline
\end{tabular}
\caption{Parameters used in the inhomogeneity criterion.}
\label{tab_nonsymmetric_mu_comparison}
\end{table}

We finally distinguish the smooth $\mathbb{S}^3$-bundle cases from the $SO(3)$-bundle cases. By \cite[pp. 119--120]{wolf1968geometry} and \cite[pp. 141--142]{wolf1984erratum}, the global forms of the relevant isotropy subgroups can be determined. The inclusion
$$
\mathfrak m\oplus\mathfrak{sp}(1)\hookrightarrow\mathfrak l
$$
integrates to a homomorphism
$$
\Phi:\mathsf{M}\times Sp(1)\longrightarrow \mathsf{L}.
$$
The fiber in the corresponding global homogeneous fibration is
$$
H/K\cong \mathrm{Sp}(1)/\mathrm{proj}_2(\ker\Phi),
$$
where $\mathrm{proj}_2$ denotes projection onto the second factor. Since $\mathsf{M}$ is connected and $\ker\Phi$ is central, the projection is either trivial or $\mathbb Z_2$. For Lie algebra pairs in Table \ref{tab_nonsymmetric Type III}, we obtain the following classification. The Lie algebra pairs $(\mathfrak m,\mathfrak l)$ that yield $\mathbb{S}^3$-bundles are

\begin{equation}
\begin{split}
&(\{0\},\mathfrak{sp}(2)),\quad (\mathfrak f_4,\mathfrak e_7),\\
&(\mathfrak{su}(m),\mathfrak{su}(2m)),\quad
(\mathfrak{so}(m),\mathfrak{sp}(m)),\quad
(\mathfrak{sp}(m),\mathfrak{so}(4m)),
\quad m\geq3\text{ odd}.
\end{split}
\end{equation}
The remaining cases give $SO(3)$-bundle orbifolds.

For the \(\mathfrak{su}(m)\subset\mathfrak{su}(2m)\) family, the kernel of the tensor product homomorphism $SU(m)\times SU(2)\to SU(2m)$ is trivial when $m$ is odd and is generated by \((-I_m,-1)\) when \(m\) is even. For the \(\mathfrak{so}(m)\subset\mathfrak{sp}(m)\) family, the two factors intersect nontrivially precisely when \(m\) is even, since \(-I_m\in\mathrm{SO}(m)\) if and only if \(m\) is even. For the \(\mathfrak{sp}(m)\subset\mathfrak{so}(4m)\) family, the lift of the subgroup to \(\mathrm{Spin}(4m)\) is \(\mathrm{Sp}(m)\times\mathrm{Sp}(1)\) when \(m\) is odd, and the central product $[\mathrm{Sp}(m)\times\mathrm{Sp}(1)]/\mathbb Z_2$ when $m$ is even; see \cite[Theorem 4]{mcinnes1999semispin}.

The exceptional cases follow directly from the global group forms in Wolf's classification. In particular, the relevant subgroups are \(\mathrm{SO}(3)_{\max}\subset G_2\), \(G_2\times\mathrm{SO}(3)\subset F_4\), and \(\mathrm{Sp}(1)\times F_4\subset E_7\), whereas $Sp(2)/Sp(1)_\mathrm{max}$ is the Berger space $B^7$. This completes the distinction.

\begin{theorem}
\label{thm_nonsymmetric_examples}
For each group-theoretic datum listed in Table~\ref{tab_nonsymmetric Type III}, the associated cohomogeneity one space admits at least one inhomogeneous Einstein metric. Among these spaces, compact Einstein manifolds are $\mathbb{S}^4$-bundle over:
\begin{enumerate}
\item
$SU(2m)/[SU(m)\times SU(2)]$ with $m\geq 3$ odd;
\item
$Sp(m)/[SO(m)\times Sp(1)]$ with $m\geq 3$ odd;
\item
$\spin(4m)/[Sp(m)\times Sp(1)]$ with $m\geq 3$ odd;
\item
$E_7/[F_4\times Sp(1)]$.
\item
The Berger space $B^7$;
\end{enumerate}
\end{theorem}

\subsection{Principal Orbits with more than two isotropy summands}
The preceding constructions mainly use a principal orbit with exactly two isotropy summands. We now consider principal orbits with more than two summands, but for which the cohomogeneity one equation admits a two summands subsystem of the form~\eqref{eqn_diagonal coho1 metric}. We give three classes of examples.

\subsubsection{Generalized Wallach spaces}
A class of homogeneous space, called the generalized Wallach spaces, is classified in \cite{nikonorov2016classification}. The isotropy representations of these spaces split into three inequivalent summands $\mathfrak{g}/\mathfrak{k}=\mathfrak{p}_1\oplus \mathfrak{p}_2\oplus \mathfrak{p}_3$, where $\mathfrak{p}_1=\mathfrak{h}/\mathfrak{k}$ and $ \mathfrak{p}_2\oplus \mathfrak{p}_3=\mathfrak{g}/\mathfrak{h}$. Let $\tilde{b}$ be the standard metric from $-B_\mathfrak{g}$. From \cite[Table 1]{nikonorov2016classification}, the Ricci endomorphism for $\tilde{f}_1^2 \left.\tilde{b}\right|_{\mathfrak{p}_1}+\tilde{f}_2^2 \left.\tilde{b}\right|_{\mathfrak{p}_2}+\tilde{f}_3^2 \left.\tilde{b}\right|_{\mathfrak{p}_3}$ is defined by
\begin{equation}
\label{eqn_ricci GWallach}
\begin{split}
\tilde{r}_1&=\frac{1}{2\tilde{f}_1^2 }+\frac{a_1}{2}\left(\frac{\tilde{f}_1^2 }{\tilde{f}_2^2 \tilde{f}_3^2 }-\frac{\tilde{f}_2^2 }{\tilde{f}_1^2 \tilde{f}_3^2 }-\frac{\tilde{f}_3^2 }{\tilde{f}_1^2 \tilde{f}_2^2 }\right),\\
\tilde{r}_2&=\frac{1}{2\tilde{f}_2^2 }+\frac{a_2}{2}\left(\frac{\tilde{f}_2^2 }{\tilde{f}_1^2 \tilde{f}_3^2 }-\frac{\tilde{f}_1^2 }{\tilde{f}_2^2 \tilde{f}_3^2 }-\frac{\tilde{f}_3^2 }{\tilde{f}_1^2 \tilde{f}_2^2 }\right),\\
\tilde{r}_3&=\frac{1}{2\tilde{f}_3^2 }+\frac{a_3}{2}\left(\frac{\tilde{f}_3^2 }{\tilde{f}_1^2 \tilde{f}_2^2 }-\frac{\tilde{f}_1^2 }{\tilde{f}_2^2 \tilde{f}_3^2 }-\frac{\tilde{f}_2^2 }{\tilde{f}_1^2 \tilde{f}_3^2 }\right),\\
\end{split}
\end{equation}
for some constants $a_i$. 

%

Table \ref{table: generalized Wallach spaces with A} lists two families of generalized Wallach spaces that yield cohomogeneity one Einstein metrics on the associated sphere bundles. For these principal orbit, we have $a_2=a_3$ and the cohomogeneity one Einstein equation admits a two summands type subsystem with $\tilde{f}_2^2=\tilde{f}_3^2$ and $\tilde{r}_2=\tilde{r}_3$. The Ricci endomorphism \eqref{eqn_ricci GWallach} becomes
\begin{equation}
\label{eqn_ricci GWallach 2}
\begin{split}
\tilde{r}_1&=\frac{1-2a_1}{2}\frac{1}{\tilde{f}_1^2}+\frac{a_1}{2}\frac{\tilde{f}_1^2}{\tilde{f}_2^4},\\
\tilde{r}_2&=\frac{1}{2\tilde{f}_2^2}-\frac{a_2}{2}\frac{\tilde{f}_1^2}{\tilde{f}_2^4}.\\
\end{split}
\end{equation}
Rescale $\tilde{b}$ properly, we have
$$
d_1=\dim(\mathfrak{p}_1),\quad  d_2=\dim(\mathfrak{p}_2\oplus \mathfrak{p}_3),\quad A=\frac{a_1(1-2a_1)(d_2-1)^2}{d_1-1},\quad \mu_\bullet=\frac{1}{1-2a_1}\frac{d_1-1}{d_2-1}.
$$
\begin{table}[H]
\centering
\begin{tabular}{|l|l|l|l|l|l|}
\hline
$\mathsf{K}$&$\mathsf{H}$&$\mathsf{G}$& $d_1$& $d_2$&$A$\\
\hline 
$S(U(m)\times U(1)\times U(1))$& $S(U(m)\times U(2))$ & $SU(m+2)$ & $2$ & $4m$ & $m\frac{(4m-1)^2}{(m+2)^2}$ \\[1ex]

$Sp(m)\times Sp(1)\times Sp(1)$& $Sp(m)\times Sp(2)$ & $Sp(m+2)$ & $4$ & $8m$ & $\frac{m}{2}\frac{(8m-1)^2}{(m+3)^2}$\\[1ex]

\hline
\end{tabular}
\caption{Generalized Wallach spaces with their structural triples.}
\label{table: generalized Wallach spaces with A}
\end{table}

Note that the first case is the twistor space already considered in Subsection~\ref{subsec_wolf}; its existence and inhomogeneity conclusions are covered by Theorem~\ref{thm_sphere_Wolf}. We thus turn to the second case. Here
$$\min\limits_{k\in[0,1]} \Xi_{4,8m}(k)= \frac{m(8m-1)^2}{8(6m+1)}.$$
We have $A<\min\limits_{k\in[0,1]} \Xi_{4,8m}(k)$ for $m\geq 18$. To verify the remaining part of the existence criterion \eqref{eqn_alternative criterion}, we compute
\begin{equation}
\begin{split}
&\frac{(m+3)^4}{262144m^2(8m-1)^4}\Theta_{4,8m}\left(\frac{m}{2}\frac{(8m-1)^2}{(m+3)^2},k\right)\\
&=(279 m^8 - 4363 m^7 - 89846 m^6 + 45998 m^5 - 4069 m^4 - 31 m^3) k^5\\
&\quad  + (677 m^7 - 5374 m^6 - 222558 m^5 + 97904 m^4 - 7187 m^3 - 58 m^2) k^4\\
&\quad + (587 m^6 - 549 m^5 - 221658 m^4 + 84234 m^3 - 4757 m^2 - 33 m) k^3\\
&\quad + (219 m^5 + 1902 m^4 - 110466 m^3 + 36768 m^2 - 1389 m - 6) k^2\\
&\quad + (30 m^4 + 990 m^3 - 27420 m^2 + 8190 m - 150) k\\
&\quad + 150 m^2 - 2700 m + 750.\\
\end{split}
\end{equation}
Each coefficient for $k^i$ is positive if $m\geq 28$. For $m=27$, the above polynomial becomes
\begin{equation}
(-9910 0362 0600 k + 1 8580 8606 2100) k^4 + 103394637000 k^3 + 2005675500 k^2 + 15661200 k + 37200,
\end{equation}
which is also positive on $(0,1)$. Therefore, we have $A<\chi_{4,8m}$ for $m\geq 27$ by \eqref{eqn_alternative criterion}. It follows that $A<\chi_{4,8m}$ for $m\geq 27$. Consequently, for $m\geq 27$ there exists an Einstein metric on the associated $\mathbb{S}^5$-bundle. Furthermore,
$$
\mu_\bullet=\frac{m+3}{8m-1}
>\frac{8}{8m-1}.
$$
Lemma~\ref{lem_inhomogeneity-2} implies that these Einstein metrics are inhomogeneous.
\begin{theorem}
\label{thm_genearlized Wallach}
For $m\geq 27$, there exists at least one inhomogeneous Einstein metric on the $\mathbb{S}^5$-bundle over $\mathrm{Gr}_2(\mathbb H^{m+2})$, with the generalized Wallach space $Sp(m+2)/[Sp(m)\times Sp(1)\times Sp(1)]$ as its principal orbit.
\end{theorem}

\subsubsection{Products of isotropy irreducible spaces $\mathsf L/[\mathsf M\times Sp(1)]$}
We next consider a product construction. Let $\mathcal{B}:=\mathsf L/[\mathsf M\times Sp(1)]$ be an irreducible space. Consider the group triple
$$(\mathsf{K},\mathsf{H},\mathsf{G})=(\mathsf{M}\times \triangle Sp(1)\times \mathsf{M},\mathsf{M}\times Sp(1) \times\mathsf{M}\times Sp(1),\mathsf{L}\times \mathsf{L}).$$
The homogeneous space $\mathsf{G}/\mathsf{K}$ is an $\mathbb{S}^3$-bundle over $\mathcal{B}\times \mathcal{B}$. The standard metric $\tilde{b}$ is induced by $-B_\mathfrak{l}-B_\mathfrak{l}$, the isotropy representation splits into three summands $\mathfrak{g}/\mathfrak{k}=\mathfrak{p}_1\oplus \mathfrak{p}_2\oplus \mathfrak{p}_3$, where $\mathfrak{p}_1=\mathfrak{sp}(1)$ and $\mathfrak{p}_2=\mathfrak{p}_3=\mathfrak{l}/[\mathfrak{m}\oplus \mathfrak{sp}(1)]$. The Ricci endomorphism for $\tilde{f}_1^2 \left.\tilde{b}\right|_{\mathfrak{p}_1}+\tilde{f}_2^2 \left.\tilde{b}\right|_{\mathfrak{p}_2}+\tilde{f}_3^2 \left.\tilde{b}\right|_{\mathfrak{p}_3}$ is defined by
\begin{equation}
\label{eqn_LW24 Ricci tensor}
\begin{split}
\tilde{r}_1&=\frac{\alpha}{2\tilde{f}_1^2}+\frac{1-\alpha}{8}\left(\frac{\tilde{f}_1^2}{\tilde{f}_2^4}+\frac{\tilde{f}_1^2}{\tilde{f}_3^4}\right),\\
\tilde{r}_2&=\frac{1+2c^*}{4\tilde{f}_2^2}-\frac{3(1-\alpha)}{2d_2}\frac{\tilde{f}_1^2}{\tilde{f}_2^4},\\
\tilde{r}_3&=\frac{1+2c^*}{4\tilde{f}_3^2}-\frac{3(1-\alpha)}{2d_2}\frac{\tilde{f}_1^2}{\tilde{f}_3^4},\\
\end{split}
\end{equation}
where $c^*$ is the Casimir constant of $\mathfrak{p}_2=\mathfrak{p}_3$ with respect to $\left.B_\mathfrak{l}\right|_{\mathfrak{m}\oplus \mathfrak{sp}(1)}$ and $B_{\mathfrak{sp}(1)}=\alpha \left.B_\mathfrak{l}\right|_{\mathfrak{sp}(1)}$.
The cohomogeneity one Einstein equation admits a subsystem with $\tilde{f}_2^2=\tilde{f}_3^2$ and $\tilde{r}_2=\tilde{r}_3$. 
We have
$$
A=\frac{\alpha(1-\alpha)(d_2-1)^2}{(1+2c^*)^2},\quad \mu_\bullet=\frac{1+2c^*}{2\alpha}\frac{d_1-1}{d_2-1}.
$$
%

We first consider $(\mathsf{M},\mathsf{L})=(Sp(m),Sp(m+1))$. These examples were studied in \cite{wang1992einstein}. In this case, we have $(d_1,d_2,A)=\left(3,8m,\frac{m(8m-1)^2}{2(m+2)^2}\right)$. The inequality $\min\limits_{k\in [0,1]}\Xi_{3,8m}(k)>A$ holds for $m\geq6$. Furthermore,
\begin{equation}
\begin{split}
&\frac{(m+2)^4}{256 m^2(8m-1)^4}\Theta_{3,8m}\left(\frac{m}{2}\frac{(8m-1)^2}{(m+2)^2},k\right)\\
&=(121856 m^8 - 365312 m^7 - 8008704 m^6 + 4846336 m^5 - 359680 m^4 - 3264 m^3) k^5\\
&\quad  + (218880 m^7 + 74304 m^6 - 14277888 m^5 + 7316928 m^4 - 454464 m^3 - 4464 m^2) k^4 \\
&\quad + (139968 m^6 + 511056 m^5 - 10255680 m^4 + 4482864 m^3 - 215568 m^2 - 1836 m) k^3 \\
&\quad + (38448 m^5 + 337716 m^4 - 3668976 m^3 + 1402380 m^2 - 44820 m - 243) k^2\\
&\quad  + (3888 m^4 + 89424 m^3 - 644436 m^2 + 226476 m - 3402) k\\
&\quad  + 8748 m^2 - 43740 m + 15309.\\
\end{split}
\end{equation} 
The coefficient for each $k^i$ is positive if $m\geq 10$. Therefore \eqref{eqn_alternative criterion} holds for $m\geq 10$. There exists at least one Einstein metric on the associated $\mathbb{S}^4$-bundle over $\mathbb{HP}^{m}\times \mathbb{HP}^m$ with $m\geq 10$. Since $\mu_\bullet=\frac{m+2}{8m-1}>\frac{6}{8m-1}=\frac{2d_1}{d_2-1}$ for $m\geq 10$, the Einstein metrics are inhomogeneous by Lemma \ref{lem_inhomogeneity-2}.

The second principal orbit is studied \cite{lauret2024einstein}. Its structural triple is $\left(3,14,\frac{2366}{729}\right)$, and 
$
\frac{2366}{729}\approx 3.25<4.89\approx \tilde{\chi}_{3,14}.
$
Furthermore, we have $\mu_\bullet=\frac{27}{13}>\frac{6}{13}=\frac{2d_1}{d_2-1}$.
By Corollary \ref{cor_d1=2,3} and Lemma \ref{lem_inhomogeneity-2}, there exists at least one inhomogeneous Einstein metric on an $\mathbb{S}^4$-bundle over $B^7\times B^7$. 

\begin{theorem}
\label{thm_S4 over product}
For $m\geq 10$, there exists at least one inhomogeneous Einstein metric on the $\mathbb{S}^4$-bundle over $\mathbb{HP}^{m}\times \mathbb{HP}^m$, with $Sp(m+1)\times Sp(m+1)/[Sp(m)\times \triangle Sp(1)\times Sp(m)]$ as its principal orbit.

There exists at least one inhomogeneous Einstein metric on the $\mathbb{S}^4$-bundle over $B^7\times B^7$.
\end{theorem}

\begin{remark}
Note that the above construction can be generalized to a principal orbit as an $\mathbb{S}^3$-bundle over $\mathcal{B}_1\times \mathcal{B}_2$, where each $\mathcal{B}_i$ is an irreducible space in the form of $\mathsf L_i/[\mathsf M_i\times Sp(1)]$ and has the same structural triple $(3,d_2,A)$. If the resulting structural triple $\left(3,2d_2,2\left(\frac{2d_2-1}{d_2-1}\right)^2 A\right)$ satisfies \eqref{eqn_alternative criterion}, there exists at least one Einstein metric on the $\Sigma \mathbb{RP}^3$- or $\mathbb{S}^4$-bundle over $\mathcal{B}_1\times \mathcal{B}_2$.
\end{remark}

\subsubsection{Ledger--Obata Spaces}
We finish with an example whose principal orbit is the Ledger--Obata space $\mathcal{L}_p:=\mathsf{L}^p/\triangle_p(\mathsf{L})$ with $\mathsf{L}=Sp(1)$. We start with the case $p=3$.
$$
(\mathsf{K},\mathsf{H},\mathsf{G})=(\triangle_3 \mathsf{L}, [\triangle_2 \mathsf{L}]\times \mathsf{L}, \mathsf{L}^3).
$$
The homogeneous space $\mathsf{G}/\mathsf{K}$ is diffeomorphic to $\mathbb S^3\times\mathbb S^3$. The fibration $\mathsf G/\mathsf K\to\mathsf G/\mathsf H$ is not integrable.

The isotropy representation has two equivalent irreducible summands. A general invariant metric need not therefore be diagonal. We restrict to the diagonal ansatz~\eqref{eqn_diagonal coho1 metric}; the Ricci tensor of a diagonal invariant metric is again diagonal in this setting, as shown in \cite{kerr1998new}.  The scalar curvatures of the corresponding homogeneous metrics are computed in \cite[Equation 7.26]{pulemotov2021variational}, and give the structural data
$(d_1,d_2,A)=\left(3,3,\frac{1}{8}\right)$
The standard homogeneous metric is induced by
$-B_{\mathfrak{sp}(1)}-B_{\mathfrak{sp}(1)}-B_{\mathfrak{sp}(1)}.$

We have $\min\limits_{k\in[0,1]}\Xi_{3,3}=-\frac{112\sqrt{63}}{1539} + \frac{364}{513} \approx 0.13>A$. We also have 
$$\Theta_{3,3}\left(\frac{1}{8},k\right)=166941 k^5 + 535086 k^4 + 635688 k^3 + 379080 k^2 + 166212 k + 52488>0$$
for any $k\in (0,1)$. Therefore, the inequality $A<\chi_{3,3}$ holds by \eqref{eqn_alternative criterion}. 

\begin{theorem}
\label{thm_baby LO space}
On $\mathbb{S}^4\times \mathbb{S}^3$ with the Ledger--Obata space $\mathcal{L}_3$ as the principal orbit, there exists at least one non-product Einstein metric.
\end{theorem}

Since $\mathfrak{g}/\mathfrak{k}$ splits into two equivalent summands, the full ansatz for the cohomogeneity one dynamcal system consits of three metric components. It is noteworthy that the nearly $G_2$ parallel system with such a principal orbit is considered in \cite{podesta2021nearly}. A straightforward computation shows a cohomogeneity one nearly $G_2$ parallel metric on $\mathbb{S}^4\times \mathbb{S}^3$ necessarily has off-diagonal metric components. Hence the Einstein metric obtained here is not nearly $G_2$ parallel.

For $p\geq 3$, the isotropy representation of $\mathsf{L}^p/\triangle_p \mathsf{L}$ splits into $p-1$ equivalent summands. The cohomogeneity one Einstein equation admits a natural two summand subsystem if $H=\triangle_{p-1}\mathsf{L}\times \mathsf{L}$, and we have a spherical fibration
$$
\mathbb{S}^3\hookrightarrow \mathcal{L}_p\rightarrow\mathcal{L}_{p-1}.
$$
If $p=2r$, then $\mathcal{L}_p$ admits another spherical fibration
$$
\mathbb{S}^3\hookrightarrow \mathcal{L}_p\rightarrow\mathcal{L}_{r}\times \mathcal{L}_r,
$$
which also admits a natural two summand subsystem by imposing equal metric scaling of the two $\mathcal{L}_r$ factors. By \cite{chen2017invariant}, we obtain the structural constants for these two homogeneous fibrations.
\begin{table}[H]
\centering
\begin{tabular}{|l|l|l|l|l|l|}
\hline
$\mathsf{K}$&$\mathsf{H}$&$\mathsf{G}$& $d_1$& $d_2$&$A$\\
\hline 
$\triangle_{p} \mathsf{L}$& $[\triangle_{r} \mathsf{L}]\times \mathsf{L}$ & $\mathsf{L}^p,\quad p=r+1,\quad r\geq 2$ & $3$ & $3p-6$ & $\frac{(p-2)(3p-7)^2}{2(p+1)^2}$ \\[1ex]

$\triangle_{p} \mathsf{L}$& $[\triangle_r \mathsf{L}]\times [\triangle_r \mathsf{L}]$ & $\mathsf{L}^{p},\quad p=2r,\quad r\geq 2$ & $3$ & $3p-6$ & $\frac{2(p-2)(3p-7)^2}{(p+4)^2}$\\[1ex]
\hline
\end{tabular}
\caption{Two Ledger--Obata families with their structural triples.}
\label{table: Ledger-Obata with A}
\end{table}

Straightforward computations show that $\min\limits_{k\in[0,1]} \Xi_{d_1,d_2}(k)>A$ is satisfied by the first fibration for all $p\geq 3$ and $\min\limits_{k\in[0,1]}\Theta_{3,3p-6}\left(\frac{(p-2)(3p-7)^2}{2(p+1)^2},k\right)>0$ for $p=3$ and $p\geq 7$. For the second fibration, we have $\min\limits_{k\in[0,1]} \Xi_{d_1,d_2}(k)>A$ for $p\geq 29$ and  $\min\limits_{k\in[0,1]}\Theta_{3,3p-6}\left(\frac{2(p-2)(3p-7)^2}{(p+4)^2},k\right)>0$ for $p\geq 45$. For the first fibration the homogeneous Einstein ratio $\mu_1$ is induced by the bi-invariant product on $\mathcal{L}_p$. For the second fibration, the homogeneous Einstein ratio $\mu_1$ gives the standard normal metric on $\mathcal{L}_p$. Hence, these Einstein metrics are inhomogeneous by Lemma \ref{lem_inhomogeneity}. Theorem \ref{thm_baby LO space} is hence generalized as the following.

\begin{theorem}
For $r=2$ or $r\geq 6$, there exists at least one non-product inhomogeneous Einstein metric on $\mathbb{S}^4\times \mathcal{L}_{r}$ with $\mathcal{L}_{r+1}$ as the principal orbit. For $r\geq 23$, there exists at least one non-product inhomogeneous Einstein metric on $\mathbb{S}^4\times \mathcal{L}_{r}\times \mathcal{L}_{r}$ with $\mathcal{L}_{2r}$ as the principal orbit.
\end{theorem}

\section{Appendix}
\subsection{An algebraic characterization of $\chi_{d_1,d_2}$}
By \cite{chi2024existence}, we have 
$$\chi_{d_1,d_2}=\min\left\{\min\limits_{k\in[0,1]} \Xi_{d_1,d_2}(k),\min_{k\in[0,1]}\Theta^+_{d_1,d_2}(k)\right\}.$$
The functions $\Xi_{d_1,d_2}$ is the rational function
\begin{equation}
\Xi_{d_1,d_2}:=\frac{d_2(d_2-1)^2}{d_1^2(2d_1+d_2k)}\frac{\xi_1(k)}{\xi_2(k)},
\end{equation}
where
\tiny
\begin{equation}
\begin{split}
\xi_1(k)&=(d_1d_2^3 - 2d_1d_2^2 - d_2^3 + d_2^2)k^3 + (2d_1^2d_2^2 - 4d_1^2d_2 - 2d_1d_2^2 + 2d_1d_2)k^2+ (d_1^3d_2 - 2d_1^3 + d_1^2d_2)k + 2d_1^3,\\
\xi_2(k)&=(d_1d_2^3 - 2d_1d_2^2 - d_2^3 - 2d_1d_2 + d_2^2)k^2  + (2d_1^2d_2^2 - 2d_1^2d_2 - 2d_1d_2^2 - 4d_1^2 + 4d_1d_2)k+ d_1^3d_2 - d_1^2d_2 + 4d_1^2.
\end{split}
\end{equation}
\normalsize
The function $\Theta^+_{d_1,d_2}(k)$ is the unique positive root of the quadratic polynomial
\begin{equation}
\begin{split}
\Theta_{d_1,d_2}(A,k)&:=4d_1^4(d_1+1)^2\theta_{2a}(k)\theta_{2b}(k)A^2-4d_1^2d_2(d_2-1)^2(d_1+1)\theta_1(k) A+\theta_{0a}(k)\theta_{0b}(k),
\end{split}
\end{equation}
where
\tiny
\begin{equation}
\label{eqn_coefficient theta}
\begin{split}
\theta_{2a}(k)&=(d_1 d_2^3 - 2 d_1 d_2^2 - d_2^3 - 2 d_1 d_2 + d_2^2) k^2\\
&\quad + (2 d_1^2 d_2^2 - 2 d_1^2 d_2 - 2 d_1 d_2^2 - 4 d_1^2 + 4 d_1 d_2) k\\
&\quad + d_1^3 d_2 - d_1^2 d_2 + 4 d_1^2,\\
&>0\\
\theta_{2b}(k)&=(2d_1^2d_2^2 - d_1d_2^3 + d_2^3 - d_2^2)k^3\\
&\quad + (4d_1^3d_2 - 4d_1^2d_2^2 - 2d_1^2d_2 + 4d_1d_2^2 - 2d_1d_2)k^2\\
&\quad + (2d_1^4 - 5d_1^3d_2 - 2d_1^3 + 5d_1^2d_2)k\\
&\quad - 2d_1^4 + 2d_1^3\\
&<0\\
\theta_{1}(k)&=(d_1^3 d_2^5 - d_1^2 d_2^5 - 4 d_1^3 d_2^3 + 3 d_1^2 d_2^4 - d_1 d_2^4 + 2 d_1 d_2^3 - d_2^4) k^5\\
&\quad  + (4 d_1^4 d_2^4 + 4 d_1^4 d_2^3 - 6 d_1^3 d_2^4 - 16 d_1^4 d_2^2 + 18 d_1^3 d_2^3 + 2 d_1^2 d_2^4  + 4 d_1^3 d_2^2 - 10 d_1^2 d_2^3 + 8 d_1^2 d_2^2 - 6 d_1 d_2^3) k^4\\
&\quad  + (6 d_1^5 d_2^3 + 12 d_1^5 d_2^2 - 14 d_1^4 d_2^3 - 20 d_1^5 d_2 + 35 d_1^4 d_2^2 + 7 d_1^3 d_2^3  + 12 d_1^4 d_2 - 29 d_1^3 d_2^2 + d_1^2 d_2^3 + 8 d_1^3 d_2 - 12 d_1^2 d_2^2) k^3\\
&\quad  + (4 d_1^6 d_2^2 + 12 d_1^6 d_2 - 16 d_1^5 d_2^2 - 8 d_1^6 + 28 d_1^5 d_2 + 8 d_1^4 d_2^2 + 8 d_1^5 - 32 d_1^4 d_2 + 4 d_1^3 d_2^2 - 8 d_1^3 d_2) k^2 \\
&\quad + (d_1^7 d_2 + 4 d_1^7 - 9 d_1^6 d_2 + 8 d_1^6 + 3 d_1^5 d_2 - 12 d_1^5 + 5 d_1^4 d_2) k\\
&\quad  - 2 d_1^7 + 2 d_1^5,\\
\theta_{0a}(k)&=k d_2^2 (d_2 - 1)^4 (2 d_1+d_2k) ((2 d_1d_2-2d_1+d_2 )k + 2 d_1^2 + 2 d_1)\\
&\geq 0,\\
\theta_{0b}(k)&=(2d_1^2-1)d_2^2k^2+(4d_1^3-2d_1^2-2d_1)d_2k+2d_1^3(d_1-1)\\
&> 0.
\end{split}
\end{equation}
\normalsize
For $\min\limits_{k\in[0,1]} \Xi_{d_1,d_2}(k)$, we have the following proposition.
\begin{proposition}
\label{prop_formula for A1}
For any $d_1,d_2\geq 2$. the inequality 
$$
\min\limits_{k\in[0,1]} \Xi_{d_1,d_2}(k)\leq \frac{d_2(d_2-1)^2}{d_1^2(d_1d_2-d_2+4)}
$$
holds. The equality is reached if $d_1\geq 4$ or $d_2=2$.
\end{proposition}
\begin{proof}
We have
\begin{equation}
\begin{split}
&\frac{\partial \Xi}{\partial k}=\frac{2d_2^2(d_2-1)^2(d_2-2)}{d_1(2d_1+d_2k)^2}\frac{g_1(k)g_2(k)}{\xi_2^2(k)}\\
\end{split}
\end{equation}
where
\begin{equation}
\begin{split}
g_1&=(d_1d_2^2 - 2d_1d_2 - d_2^2 + d_2)k^2 + (2d_1^2d_2 - 2d_1^2 - 2d_1d_2 + 2d_1)k + d_1^3 - d_1^2,\\
&=d_2(d_1-1)(d_2-1)k^2-d_1d_2k^2 + d_1(2d_1 d_2 - 2d_1 - 2 d_2 + 2)k + d_1^3 - d_1^2\\
&>  d_1(2d_1 d_2 - 2d_1 - 3 d_2 + 2)k\\
&\geq 0,\\
g_2&=(d_1d_2^2 + d_1d_2 - d_2^2)k^2 + (2d_1^2d_2 + 2d_1^2 - 4d_1d_2)k + d_1^3 - 4d_1^2.
\end{split}
\end{equation}
The coefficients of $k^2$ and $k$ in $g_2$ are positive. Therefore, we have $g_2\geq 0$ if $d_1\geq 4$. If $d_1\in \{2,3\}$, we have 
\begin{align*}
d_1=2:&\quad g_2=(d_2^2 + 2d_2)k^2 + 8k -8,\\
d_1=3:&\quad g_2=(2d_2^2 + 3d_2)k^2 + (6 d_2 +18)k -9,
\end{align*}
which both have a real root in $(0,1)$ for any $d_2\geq 2$.

If $d_1\geq 4$, the function $\Xi_{d_1,d_2}$ monotonically increases. If $d_2=2$, the function $\Xi_{d_1,2}$ is a constant. For these two cases, we have 
$$\min\limits_{k\in[0,1]} \Xi_{d_1,d_2}=\Xi_{d_1,d_2}(0)=\frac{d_2(d_2-1)^2}{d_1^2(d_1d_2-d_2+4)}.$$
If $d_1\in\{2,3\}$ and $d_2\geq 3$, the function decreases and then increases. Thus $\min\limits_{k\in[0,1]} \Xi_{d_1,d_2}<\frac{d_2(d_2-1)^2}{d_1^2(d_1d_2-d_2+4)}$. In summary, we have
\begin{equation}
\min\limits_{k\in[0,1]} \Xi_{d_1,d_2}(k)=\left\{\begin{array}{ll}
\Xi_{2,d_2}\left(\frac{2\sqrt{2d_2^2+4d_2+4}-4}{d_2(d_2+2)}\right)& d_1=2, d_2\geq 3\\
\Xi_{3,d_2}\left(\frac{3\sqrt{3d_2^2+9d_2+9}-3d_2-9}{d_2(2d_2+3)}\right)& d_1=3, d_2\geq 3\\
\frac{d_2(d_2-1)^2}{d_1^2(d_1d_2-d_2+4)}& d_1\geq 4, \text{ or } d_2 =2\\
\end{array}\right.,
\end{equation}
where
\tiny
\begin{equation}
\label{eqn_min_F d1=2,3}
\begin{split}
\Xi_{2,d_2}\left(\frac{2\sqrt{2d_2^2+4d_2+4}-4}{d_2(d_2+2)}\right)&=\frac{(d_2 - 1)^2 ((4 d_2^3 - 8 d_2 - 16) \sqrt{2 d_2^2 + 4 d_2 + 4} - 5d_2^4 - 12 d_2^3 + 8 d_2^2 + 32 d_2 + 32)}{4 d_2(d_2^3 - 8 d_2^2 - 16 d_2 - 16)},\\
\Xi_{3,d_2}\left(\frac{3\sqrt{3d_2^2+9d_2+9}-3d_2-9}{d_2(2d_2+3)}\right)&=\frac{(d_2 - 1)^2 ((4 d_2^3 + 4 d_2^2 - 12 d_2 - 24) \sqrt{3 d_2^2 + 9 d_2 + 9} - 6 d_2^4 - 23 d_2^3 + 72 d_2 + 72)}{9 d_2(2 d_2^3 - 9 d_2^2 - 36 d_2 - 36)}.
\end{split}
\end{equation}
\normalsize
\end{proof}
By \cite{chi2024existence}, the polynomial $\Theta_{d_1,d_2}(k)$ is concave down. Therefore, for a fixed structural triple $(d_1,d_2,A)$, the inequality $A<\chi_{d_1,d_2}$ is equivalent to 
\begin{equation}
\label{eqn_alternative criterion}
\begin{split}
\min\limits_{k\in[0,1]} \Xi_{d_1,d_2}(k)&>A\\
\min\limits_{k\in[0,1]}\Theta_{d_1,d_2}(A,k)&> 0
\end{split}
\end{equation}

\subsection{Estimates of $\chi_{d_1,d_2}$}
\begin{proposition}
\label{prop_tilde_chi}
For $d_1\in\{2,3\}$, define 
$$\tilde{\chi}_{d_1,d_2}=
\left\{
\begin{array}{ll}
4d_2\frac{(d_2-1)^2}{(d_2+8)^2}&d_1=2\\
d_2\frac{(d_2-1)^2}{(d_2+8)^2}&d_1=3
\end{array}\right.
$$
The inequality $\chi_{d_1,d_2}>\tilde{\chi}_{d_1,d_2}$
holds for $d_1\in \{2,3\}$ and any $d_2\geq 2$.
\end{proposition}
\begin{proof}
By \eqref{eqn_min_F d1=2,3}, we directly verify that $\tilde{\chi}_{d_1,d_2}<\min\limits_{k\in[0,1]} \Xi_{d_1,d_2}(k)$ for $d_1\in \{2,3\}$. 

We check $\min\limits_{k\in[0,1]}\Theta_{d_1,d_2}(\tilde{\chi}_{d_1,d_2},k)\geq 0$ in the following. For $d_1=2$ we have 
\begin{equation}
\begin{split}
&\frac{(d_2+8)^4}{d_2^2(d_2-1)^4}\Theta_{2,d_2}\left(\frac{4d_2(d_2-1)^2}{(d_2+8)^2},k\right)\\
&=(35d_2^8 + 324d_2^7 - 10688d_2^6 + 81664d_2^5 - 95232d_2^4 - 28672d_2^3)k^5\\
&\quad + (324d_2^7 + 5568d_2^6 - 96000d_2^5 + 516096d_2^4 - 503808d_2^3 - 196608d_2^2)k^4 \\
&\quad + (1056d_2^6 + 28032d_2^5 - 336384d_2^4 + 1253376d_2^3 - 933888d_2^2 - 393216d_2)k^3\\
&\quad + (1472d_2^5 + 65280d_2^4 - 536576d_2^3 + 1392640d_2^2 - 589824d_2 - 262144)k^2 \\
&\quad + (768d_2^4 + 76800d_2^3 - 319488d_2^2 + 589824d_2)k + 36864d_2^2
\end{split}
\end{equation}
The coefficient for each $k^i$ is positive given that $d_2\geq 2$. 

For $d_1=3$, we have 
\begin{equation}
\begin{split}
&\frac{(d_2+8)^4}{d_2^2(d_2-1)^4}\Theta_{3,d_2}\left(\frac{d_2(d_2-1)^2}{(d_2+8)^2},k\right)\\
&=(119d_2^8 + 1114d_2^7 - 23088d_2^6 + 228448d_2^5 - 76864d_2^4 - 6528d_2^3)k^5 \\
&\quad + (1710d_2^7 + 27684d_2^6 - 268128d_2^5 + 2570688d_2^4 - 766080d_2^3 - 71424d_2^2)k^4 \\
&\quad + (8748d_2^6 + 201096d_2^5 - 1273536d_2^4 + 11664000d_2^3 - 2979072d_2^2 - 235008d_2)k^3\\
&\quad  + (19224d_2^5 + 642384d_2^4 - 3037824d_2^3 + 26742528d_2^2 - 5239296d_2 - 248832)k^2\\
&\quad + (15552d_2^4 + 964224d_2^3 - 3359232d_2^2 + 31477248d_2 - 3483648)k\\
&\quad + 559872d_2^2 - 1119744d_2 + 15676416
\end{split}
\end{equation}
The coefficient for each $k^i$ above is positive given that $d_2\geq 2$. 
The proof is complete.
\end{proof}

\textbf{Acknowledgement.}
The author would like to thank the organizers of the conference ``Einstein Spaces and Special Geometry'' at the Institut Mittag-Leffler in July 2023, where part of this work was presented. The author thanks Christoph B\"ohm, Andrew Dancer, Lorenzo Foscolo, and Claude LeBrun for insightful discussions during the conference. Special thanks to Christoph B\"ohm for helpful suggestions that improved the exposition and overall structure of the paper. The author thanks McKenzie Wang and Xiping Zhu for valuable comments on an early draft of this paper. The author also thanks Yicun Wu for technical support.

\textbf{AI Disclosure Statement.}
Generative AI tools (ChatGPT) were used to assist with auxiliary mathematical calculations, the derivation and verification of intermediate formulas, consistency checks of tables and numerical constants, literature and reference checks, and the refinement of the manuscript's exposition. The central research framework, mathematical ideas, and principal results were developed by the author, who takes full responsibility for the mathematical content of this work.

\bibliography{BIB}
\bibliographystyle{alpha}
\end{document}